\documentclass[12pt]{amsart}
\usepackage[margin=1in]{geometry}
\usepackage{amsmath,amssymb,amsthm,mathtools}
\usepackage{esint}
\usepackage{tikz, enumerate}
\usepackage[hidelinks]{hyperref}
\hypersetup{pdftitle={Quasiconformal Jacobians cannot blow up on every null set},
  pdfauthor={Leonid V. Kovalev}}

\newtheorem{theorem}{Theorem}[section]
\newtheorem{proposition}[theorem]{Proposition}
\newtheorem{lemma}[theorem]{Lemma}

\theoremstyle{definition}
\newtheorem{question}[theorem]{Question}
\numberwithin{equation}{section}

\newcommand{\R}{\mathbb{R}}
\newcommand{\dist}{\operatorname{dist}}
\newcommand{\diam}{\operatorname{diam}}
\newcommand{\len}{\operatorname{length}}

\title[Quasiconformal Jacobians cannot blow up on every null set]
{Quasiconformal Jacobians cannot\\ blow up on every null set}

\author{Leonid V. Kovalev}
\address{215 Carnegie, Department of Mathematics, Syracuse University,
Syracuse, NY 13244, USA}
\email{lvkovale@syr.edu}



\begin{document}
\begin{abstract}
We construct a compact null set $E\subset\R^n$, $n\ge2$, such that for every quasiconformal self-map of $\R^n$ there is a point of $E$ at which the averages of its Jacobian over shrinking balls remain bounded. This gives a negative answer to a question of Bonk, Heinonen and Saksman.
\end{abstract}
\maketitle

\section{Introduction}\label{sec-intro}

A homeomorphism $f\colon \R^n\to \R^n$, $n\ge 2$, is quasiconformal if it is locally $W^{1,n}$ and there exists a constant $K$ such that $\|Df\|^n \le K J_f$ a.e., where $J_f=\det Df$ is the Jacobian determinant. (To specify the constant, we say that $f$ is $K$-quasiconformal.) Such Jacobians $J_f$, and weight functions comparable to $J_f$, have been studied for a long time, from the $A_\infty$ condition \cite{Gehring73} and its strong version \cite{DavidSemmes,Laakso,Semmes} to logarithmic potentials and conformal metrics \cite{Austin,BHSflows,CPY,Wang}, but continue to elude an analytic characterization. Finding one is known as the quasiconformal Jacobian problem \cite{BHS,DavidSemmes}. In connection with it, Bonk, Heinonen and Saksman \cite[Question~4.4]{BHS} asked whether for every Borel set $E\subset\R^2$ of area zero there is a quasiconformal map $f\colon\R^2\to\R^2$ such that
\begin{equation}\label{eq-question}
 \lim_{r\downarrow0}\fint_{B(x,r)} J_f(y)\,dy=\infty
 \qquad\text{for every }x\in E,
\end{equation}
where $\fint$ is the integral average. The following theorem gives a negative answer in every dimension $n\ge2$, with additional quantitative information.

\begin{theorem}\label{thm-main}
For every $n\ge2$ there is a compact set $E\subset Q=[0,1]^n$ of Lebesgue measure zero such that for every $K\ge1$ and every $K$-quasiconformal homeomorphism $f\colon\R^n\to\R^n$ there exists $x\in E$ satisfying
\begin{equation}\label{eq-averages}
 \sup_{0<r\le1}\fint_{B(x,r)} J_f(y)\,dy \le C\fint_Q J_f(y)\,dy,
\end{equation}
where $C$ depends only on $n$ and $K$.
\end{theorem}

The set $E$ is a version of the Sierpi\'nski carpet: starting with $Q$, we repeatedly divide cubes into smaller ones and remove the central ones. The removed cubes will be called holes. Their relative size slowly decreases from one step to the next, so that the holes are large enough for $E$ to have measure zero, but small enough for a path to go around them without becoming much longer.

Bishop \cite{BishopWeight} constructed an $A_1$ weight on $\R^2$ that is not comparable to any quasiconformal Jacobian, and asked whether there is a compact null set $E\subset\R^2$ such that no $A_1$ weight, or even no locally integrable function, that blows up on $E$ is comparable to a quasiconformal Jacobian \cite[Questions~4.1 and~4.2]{BishopWeight}. Here $w$ blows up on $E$ if $w(y)\to\infty$ as $\dist(y,E)\to0$. The set in Theorem~\ref{thm-main} has this property, because the averages of such $w$ over $B(x,r)$ tend to infinity as $r\to0$ for every $x\in E$. For $K$-quasiconformal maps with $K$ close to~$1$, a set with this property was constructed in \cite[Corollary~1.2]{BishopCarpet}.

Bishop's approach in \cite{BishopWeight,BishopCarpet} is based on the fact that \eqref{eq-question} fails if $f(E)$ contains a rectifiable arc. Indeed, \eqref{eq-question} implies that $|f(y)-f(x)|/|y-x|\to\infty$ as $y\to x$ for every $x\in E$; see \eqref{eq-average} below. Therefore, the composition of $f^{-1}$ with the arclength parametrization of an arc in $f(E)$ has zero derivative everywhere, which is impossible since $f^{-1}$ is injective. If the images of the holes are small in comparison with their surroundings, one can find an arc in $f(E)$ by starting with a line segment and making small detours around these images. In \cite{BishopWeight} this is ensured by the choice of the weight, and in \cite{BishopCarpet} by the assumption that $K$ is close to~$1$. In general, $f(E)$ may fail to contain rectifiable arcs: by \cite[Theorem~1.1]{BishopCarpet} this happens for some quasiconformal image of the carpet constructed there.

To cover all values of $K$, we allow the path to cross the images of some holes. By the \emph{stretch} of a cube $P$ we mean the ratio $\diam f(P)/\diam P$. Our paths go around the images of the holes with moderate stretch, but may cross the images of the holes with large stretch. Such a path need not lie in $f(E)$, so the proof does not show that $f(E)$ contains a rectifiable arc; compare \cite[Question~4.3]{BishopWeight}.

The proof is organized as follows. In Section~\ref{sec-carpet} we construct $E$ and show that \eqref{eq-averages} holds if there is a sequence of nested cubes that shrinks to a point $x\in E$ and whose stretch is bounded by a multiple of the stretch of~$Q$. Suppose that there is no such sequence. In Section~\ref{sec-main} we find a cube $W$ that is covered by finitely many smaller cubes, each of which either is a hole or has much larger stretch than~$W$. The images of the holes whose stretch is not large turn out to be small in comparison with their surroundings. This allows us to find a path $\Gamma\subset f(W)$ that avoids these images, has diameter comparable to $\diam f(W)$, and is not much longer than that (Sections~\ref{sec-path} and~\ref{sec-detour}). Thus $\Gamma$ is covered by the images of cubes with large stretch. Since $\Gamma$ is short and $f^{-1}$ contracts each of these images by a large factor, the diameter of $f^{-1}(\Gamma)$ is much smaller than $\diam W$. This contradicts the quasisymmetry of $f^{-1}$.

In Section~\ref{sec-dimension} we show that $E$ has Hausdorff dimension $n$, and discuss what is known about \eqref{eq-question} for sets of smaller dimension.

\section{Distortion estimates}\label{sec-distortion}

Throughout the paper, $f$ is a $K$-quasiconformal map of $\R^n$ onto itself, $n\ge2$. We write $C$ for positive constants that depend only on $n$ and $K$, and $C_n$ for those that depend only on $n$. Their values may change from one occurrence to another. The open ball with center $x$ and radius $r$ is denoted by $B(x,r)$, and $|G|$ is the Lebesgue measure of a set~$G$.

Both $f$ and $f^{-1}$ are quasisymmetric; see \cite{Gehring62} and \cite[Theorem~11.14]{Heinonen}. This means that there is an increasing function $\eta\colon(0,\infty)\to(0,\infty)$, which depends only on $n$ and $K$, such that the implication
\begin{equation}\label{eq-qs}
 |u-v|\le t|u-w|\quad\Longrightarrow\quad
 |h(u)-h(v)|\le\eta(t)|h(u)-h(w)|
\end{equation}
holds for $h=f$ and for $h=f^{-1}$, for all $u,v,w\in\R^n$ and all $t>0$. Letting $v=w$ we see that $\eta(t)\ge1$ when $t\ge1$.

\begin{lemma}\label{lem-distortion}
Let $b=1/(2\eta(\sqrt n))$, so that $0<b\le1/2$.
\begin{enumerate}[\upshape (a)]
\item If $|y-x|=r>0$, then
\begin{equation}\label{eq-average}
 \fint_{B(x,r)}J_f\le C\left(\frac{|f(y)-f(x)|}{r}\right)^n.
\end{equation}
\item If $P$ is a cube with center $z$, then $f(P)$ contains the ball $B(f(z),b\diam f(P))$. Consequently,
\begin{equation}\label{eq-volume}
 (\diam f(P))^n\le C\int_PJ_f.
\end{equation}
\end{enumerate}
\end{lemma}

\begin{proof}
Since $f$ is absolutely continuous in measure \cite[Theorem~33.2]{Vaisala}, we have $|f(G)|=\int_GJ_f$ for every Borel set $G$. By \eqref{eq-qs} with $t=1$, the set $f(B(x,r))$ is contained in a ball of radius $\eta(1)|f(y)-f(x)|$. Comparing the volumes of these sets yields~(a).

To prove (b), choose $v\in P$ such that $|f(v)-f(z)|\ge\frac12\diam f(P)$. Every point $w$ on the boundary of $P$ satisfies $|v-z|\le\sqrt n\,|w-z|$, and therefore $|f(v)-f(z)|\le\eta(\sqrt n)|f(w)-f(z)|$. Thus the distance from $f(z)$ to the boundary of $f(P)$ is at least $b\diam f(P)$. This proves the first statement, and \eqref{eq-volume} follows by comparing volumes.
\end{proof}

\section{The carpet and nested cubes}\label{sec-carpet}

\subsection*{Triadic cubes}
For $m=0,1,2,\dots$ divide $Q=[0,1]^n$ into $3^{mn}$ closed cubes with side length $3^{-m}$. We call them \emph{triadic cubes of level $m$}. Each of them is the union of $3^n$ triadic cubes of level $m+1$, which are called its \emph{children}. Given two triadic cubes, either their interiors are disjoint or one of the cubes contains the other.

\subsection*{Construction}
Let $0=m_0<m_1<m_2<\cdots$ be integers, to be chosen below. We start with the cube $Q$, which we consider retained at step $0$. At step $j=1,2,\dots$ each cube $P$ retained at the previous step is divided into triadic cubes of level $m_j$. We remove the one that has the same center as $P$, and retain the others. Thus the cubes retained at step $j$ have level $m_j$. Let $E_j$ be their union, and let $E=\bigcap_{j=1}^\infty E_j$.

\begin{figure}[ht]
\centering
\begin{tikzpicture}[scale=4.8,font=\small]
  \foreach \i in {0,1,2} \foreach \k in {0,1,2} {
    \draw[black!45,very thin] (\i/3,\k/3) rectangle ++(1/3,1/3);
    \fill[black!65] (\i/3+4/27,\k/3+4/27) rectangle ++(1/27,1/27);
  }
  \fill[black!65] (1/3,1/3) rectangle (2/3,2/3);
  \draw (0,0) rectangle (1,1);
  \draw[line width=.9pt] (2/3,2/3) rectangle (1,1);
  \node[right] at (1.01,.95) {$V^*$};
  \draw[black!70,thin] (2/3+5.2/27,2/3+4.5/27) -- (1.05,2/3+4.5/27);
  \node[right] at (1.04,2/3+4.5/27) {$V$};
\end{tikzpicture}
\caption{The first two steps of the construction in the plane, drawn with $M_1=3$ and $M_2=9$ for illustration. The holes are dark.}
\label{fig-carpet}
\end{figure}
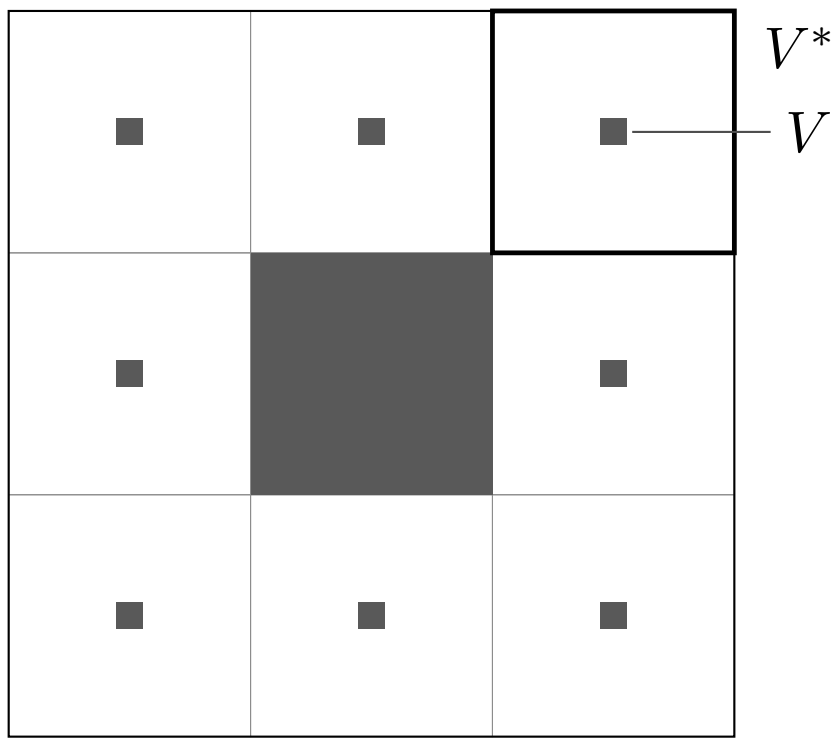

The removed cubes are called \emph{holes}. For a hole $V$ we write $V^*$ for the cube from which it was removed. If $V$ is removed at step $j$, then $V^*$ is retained at step $j-1$ and has the same center as $V$ (Figure~\ref{fig-carpet}). The ratio of the side lengths of $V^*$ and $V$ is $M_j=3^{m_j-m_{j-1}}$.

We choose $M_j$ to be the smallest power of $3$ such that $M_j^n\ge j+1$, which determines the integers $m_j$. Since $j+1\le M_j^n<3^n(j+1)$, we have
\begin{equation}\label{eq-sums}
 \sum_{j=1}^\infty M_j^{-n}=\infty\qquad\text{and}\qquad
 \sum_{j=1}^\infty M_j^{-(n+1)}<\infty.
\end{equation}
At step $j$ the volume is multiplied by $1-M_j^{-n}$. Hence $|E|=\prod_{j=1}^\infty(1-M_j^{-n})=0$ by the first part of~\eqref{eq-sums}.

The second part of \eqref{eq-sums} will allow us to go around the holes without adding too much length. Here is a heuristic reason for the exponent $n+1$. Among the lines passing through $V^*$, only a fraction of order $M_j^{-(n-1)}$ comes close to~$V$. Such a line can be modified to go around $V$ so that its length within $V^*$ increases by a fraction of order $M_j^{-2}$. On average, this amounts to a fraction of order $M_j^{-(n+1)}$. In the plane, the conditions \eqref{eq-sums} were used by Bishop \cite[Section~2]{BishopWeight}.

Let $d_j=3^{-m_j}\sqrt n$, which is the diameter of the cubes retained or removed at step~$j$. Note that $d_j=d_{j-1}/M_j\le d_{j-1}/3$.

\subsection*{Stretch}
Recall that the stretch of a cube $P$ is the ratio
\[
 s(P)=\frac{\diam f(P)}{\diam P}.
\]
If $P'$ is a child of $P$, then $f(P')\subset f(P)$ and $\diam P'=\frac13\diam P$, which implies
\begin{equation}\label{eq-child}
 s(P')\le3s(P).
\end{equation}

A \emph{branch} is an infinite sequence of triadic cubes $P_0\supset P_1\supset P_2\supset\cdots$ such that $P_0$ is a retained cube, each $P_{i+1}$ is a child of $P_i$, and none of the cubes $P_i$ is a hole. It follows that the common point of the cubes $P_i$ belongs to~$E$.

\begin{lemma}\label{lem-branch}
Let $Q=P_0\supset P_1\supset\cdots$ be a branch such that $s(P_i)\le A\,s(Q)$ for all $i$, where $A$ is a constant. Then the common point $x$ of the cubes $P_i$ satisfies \eqref{eq-averages} with $C$ that depends only on $n$, $K$, and $A$.
\end{lemma}

\begin{proof}
Given $0<r\le1$, let $P$ be the first cube in the branch with $\diam P\le r$. Since $\diam Q=\sqrt n>r$, we have $r/3<\diam P\le r$. Choose $w\in P$ such that $|w-x|\ge\frac12\diam P$. If $|y-x|=r$, then $|y-x|\le6|w-x|$, and \eqref{eq-qs} yields
\[
 |f(y)-f(x)|\le\eta(6)|f(w)-f(x)|\le\eta(6)\diam f(P)
 \le\eta(6)A\,s(Q)\,r.
\]
By \eqref{eq-average} the average of $J_f$ over $B(x,r)$ is at most $C(A\,s(Q))^n$. It remains to note that $s(Q)^n\le C\fint_QJ_f$ by \eqref{eq-volume}.
\end{proof}

We will find such a branch by starting with a sufficiently small cube.

\begin{proposition}\label{prop-branch}
There exist $A$ and $j_0$, depending only on $n$ and $K$, such that every cube $P_0$ retained at step $j_0$ or later is the first cube of a branch $P_0\supset P_1\supset\cdots$ with $s(P_i)\le A\,s(P_0)$ for all~$i$.
\end{proposition}

\begin{proof}[Proof of Theorem~\ref{thm-main} assuming Proposition~\ref{prop-branch}]
Let $P_0$ be any cube retained at step $j_0$, and let $P_1,P_2,\dots$ be as in the proposition. The triadic cubes that contain $P_0$, followed by $P_1,P_2,\dots$, form a branch whose first cube is $Q$. If a triadic cube $P$ contains $P_0$, then $\diam f(P)\le\diam f(Q)$ and $\diam P\ge\diam P_0=3^{-m_{j_0}}\diam Q$, hence $s(P)\le3^{m_{j_0}}s(Q)$. In particular, this holds for $P=P_0$, and therefore $s(P_i)\le3^{m_{j_0}}A\,s(Q)$ for all $i$. Since $m_{j_0}$ and $A$ depend only on $n$ and $K$, the theorem follows from Lemma~\ref{lem-branch} with $3^{m_{j_0}}A$ in place of~$A$.
\end{proof}

The same argument applies to every cube $P_0$ retained at step $j\ge j_0$, with a constant that also depends on $j$. It provides a point of $E\cap P_0$ at which the averages of $J_f$ over balls of radius at most $1$ are bounded. Since every neighborhood of a point of $E$ contains such a cube $P_0$, the points with this property are dense in~$E$.

\section{The main argument}\label{sec-main}

In this section we prove Proposition~\ref{prop-branch}. The proof relies on the following statement, which will be proved in Section~\ref{sec-path}. It provides a short path in the image of a cube $W$ that avoids the images of certain holes contained in~$W$. By a \emph{closed polygonal path} we mean a continuous piecewise affine map of the circle $S^1$ into $\R^n$. We use closed paths because they have no endpoints, which would require separate consideration.

\begin{proposition}\label{prop-path}
For every $A\ge1$ there is $j_0$, depending only on $n$, $K$, and $A$, with the following property. Let $W$ be a triadic cube with $s(W)\ge1$, and let $\mathcal H$ be a finite set of holes removed after step $j_0$ such that
\begin{equation}\label{eq-H}
 V^*\subset W,\qquad s(V^*)\ge1,\qquad s(V)\le A
 \qquad\text{for every }V\in\mathcal H.
\end{equation}
Then there is a closed polygonal path $\Gamma\subset f(W)$ that is disjoint from $f(V)$ for every $V\in\mathcal H$ and satisfies
\begin{equation}\label{eq-path}
 \diam\Gamma\ge\frac b2\diam W,\qquad
 \len(\Gamma)\le4b\diam W,
\end{equation}
where $b$ is the constant from Lemma~\ref{lem-distortion}.
\end{proposition}

The last two conditions in \eqref{eq-H} ensure that $f(V)$ is much smaller than $f(V^*)$. Indeed, if $V$ is removed at step $j$, then they imply $\diam f(V)\le(A/M_j)\diam f(V^*)$. Therefore, the heuristic argument from Section~\ref{sec-carpet} applies to $f(V)$ and $f(V^*)$ as well as to $V$ and~$V^*$.

\begin{proof}[Proof of Proposition~\ref{prop-branch}]
Let $A=11\,\eta(2)\,\eta(6/b)$. Since $\eta\ge1$ on $[1,\infty)$, we have $A\ge11$. Let $j_0$ be as in Proposition~\ref{prop-path} for this value of $A$, and let $P_0$ be a cube retained at step $j_0$ or later. Multiplying $f$ by a positive constant, we may assume that $s(P_0)=1$.

We call a triadic cube $P\subset P_0$ \emph{good} if every triadic cube $P'$ such that $P\subset P'\subset P_0$ satisfies $s(P')\le A$ and is not a hole. Thus $P_0$ is good, and if $P$ is good, then so are all triadic cubes $P'$ with $P\subset P'\subset P_0$.

If there are infinitely many good cubes, then for $i=0,1,2,\dots$ we can choose $P_{i+1}$ to be a child of $P_i$ that contains infinitely many good cubes. All cubes $P_i$ are good, so they form the desired branch. Suppose, toward a contradiction, that there are only finitely many good cubes.

\smallskip
\emph{Step 1: choosing a cube $W$.} In order to apply Proposition~\ref{prop-path}, we need a cube inside of which the stretch of good cubes is bounded from below by~$1$. Among the good cubes with stretch at most $1$, let $P$ be a cube of the highest level, that is, of the smallest size. Then every good cube strictly contained in $P$ has stretch greater than~$1$. Let $W$ be any child of $P$ other than the concentric one. We claim that $W$ has the following properties:
\begin{enumerate}[\upshape (i)]
\item $W$ is good, and $1<s(W)\le3$;
\item $V^*\subset W$ for every hole $V\subset W$.
\end{enumerate}

To prove (ii), consider a hole $V\subset P$. Since $V^*$ and $P$ both contain $V$, one of them contains the other. Suppose that $P\subset V^*$. The common center of $V$ and $V^*$ is then also the center of $P$, because $V^*$ is divided into an odd number of triadic cubes of the same size as $P$ in each direction. Since $P$ is not a hole, it follows that $V$ is contained in the concentric child of~$P$. Consequently, if $V\subset W$, then $V^*$ is strictly contained in $P$. Hence $V^*$ is contained in a child of $P$, and this child is $W$ because $V\subset W$. This proves~(ii).

If $W$ were a hole, then (ii) would imply $W^*\subset W$, which is impossible because $W^*$ is larger than $W$. Also, $s(W)\le3s(P)\le3<A$ by \eqref{eq-child}. Therefore, $W$ is good, and $s(W)>1$ by the choice of $P$. This proves~(i).

\smallskip
\emph{Step 2: covering $W$.} Starting with $W$, we repeatedly replace each good cube by its children. This process stops, because there are only finitely many good cubes. The result is a finite collection of triadic cubes that cover $W$. None of them is good, but each is a child of a good cube, and therefore each of them is a hole or has stretch greater than~$A$. Let $\mathcal L$ consist of the cubes in this collection with stretch greater than $A$, and let $\mathcal H$ consist of the remaining ones. Thus $\mathcal H$ is a set of holes with stretch at most~$A$. Some cubes in $\mathcal L$ may be holes as well, but the path will not have to avoid their images.

Let us check that Proposition~\ref{prop-path} applies to $W$ and $\mathcal H$. Consider $V\in\mathcal H$. By (ii) we have $V^*\subset W\subset P_0$, so $V$ is removed after step $j_0$. The cube $V$ is a child of a good cube, which is contained in $V^*$. Hence $V^*$ is also good, and $s(V^*)>1$ by the choice of~$P$. Thus \eqref{eq-H} holds. Let $\Gamma$ be the path provided by Proposition~\ref{prop-path} (Figure~\ref{fig-path}).

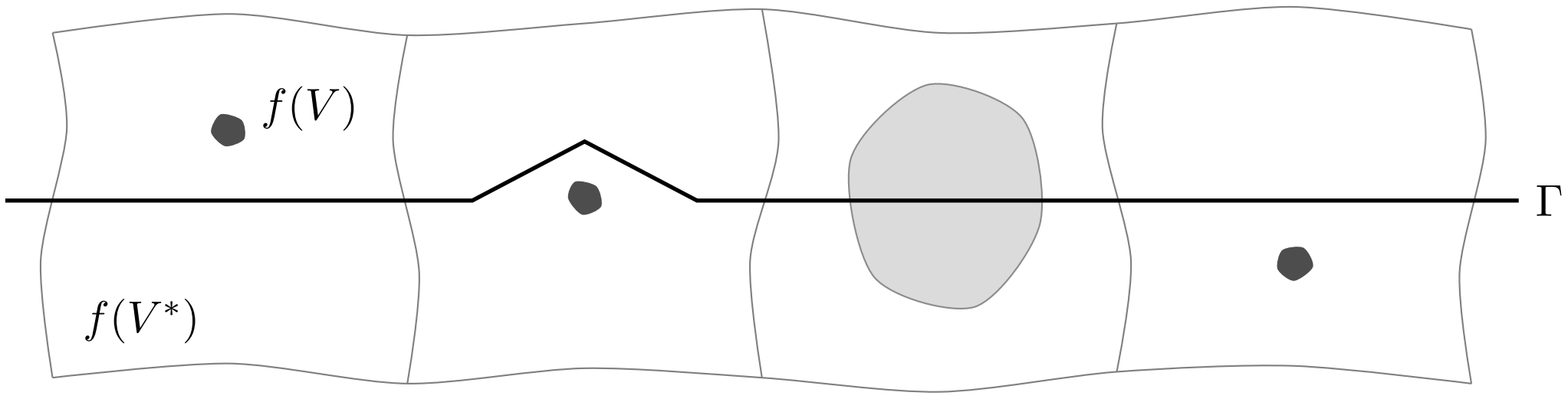
\begin{figure}[ht]
\centering
\begin{tikzpicture}[scale=1.02,font=\small]
  % images of the cubes V^*
  \begin{scope}[black!50,thin]
    \draw plot[smooth] coordinates {(0,1.42) (1.5,1.58) (3,1.4) (4.5,1.5) (6,1.62) (7.5,1.42) (9,1.5) (10.5,1.64) (12,1.45)};
    \draw plot[smooth] coordinates {(0,-1.5) (1.5,-1.38) (3,-1.55) (4.5,-1.42) (6,-1.5) (7.5,-1.62) (9,-1.45) (10.5,-1.4) (12,-1.55)};
    \draw plot[smooth] coordinates {(0,1.42) (.12,.6) (-.1,-.5) (0,-1.5)};
    \draw plot[smooth] coordinates {(3,1.4) (2.88,.5) (3.1,-.6) (3,-1.55)};
    \draw plot[smooth] coordinates {(6,1.62) (6.14,.5) (5.9,-.5) (6,-1.5)};
    \draw plot[smooth] coordinates {(9,1.5) (8.88,.6) (9.12,-.5) (9,-1.45)};
    \draw plot[smooth] coordinates {(12,1.45) (12.12,.5) (11.9,-.6) (12,-1.55)};
  \end{scope}
  % holes of moderate stretch
  \fill[black!70] plot[smooth cycle] coordinates {(1.42,.73) (1.6,.68) (1.62,.52) (1.46,.46) (1.34,.58)};
  \fill[black!70] plot[smooth cycle] coordinates {(4.42,.16) (4.6,.12) (4.64,-.05) (4.48,-.12) (4.36,.02)};
  \fill[black!70] plot[smooth cycle] coordinates {(10.4,-.42) (10.58,-.4) (10.66,-.56) (10.5,-.68) (10.36,-.58)};
  % hole of large stretch
  \filldraw[fill=black!14,draw=black!45] plot[smooth cycle] coordinates {(6.75,.35) (7.4,.98) (8.2,.7) (8.35,-.2) (7.8,-.9) (6.95,-.65)};
  % the path
  \draw[line width=1pt] (-.4,0) -- (3.55,0) -- (4.5,.5) -- (5.45,0) -- (12.4,0);
  % labels
  \node[right] at (12.4,0) {$\Gamma$};
  \node[anchor=west] at (1.62,.78) {$f(V)$};
  \node at (.75,-1.02) {$f(V^*)$};
\end{tikzpicture}
\caption{The path $\Gamma$ goes around the images of the holes in $\mathcal H$ (dark), but is allowed to cross the images of the holes in $\mathcal L$ (light).}
\label{fig-path}
\end{figure}

\smallskip
\emph{Step 3: contradiction.} Let $g=f^{-1}$, and choose $u,v\in\Gamma$ such that $|u-v|=\diam\Gamma$. We will estimate $|g(u)-g(v)|$ from below and from above.

By \eqref{eq-path} and (i) we have $|u-v|\ge\frac b2\diam W\ge\frac b6\diam f(W)$. Hence $|u-w|\le\frac6b|u-v|$ for every $w\in f(W)$, and \eqref{eq-qs} implies $|g(u)-g(w)|\le\eta(6/b)|g(u)-g(v)|$. Since $g(w)$ can be any point of $W$, it follows that
\begin{equation}\label{eq-lower}
 \diam W\le2\,\eta(6/b)\,|g(u)-g(v)|.
\end{equation}

For the upper bound, note that $\Gamma$ is covered by the sets $f(V)$ with $V\in\mathcal L$, because it is disjoint from $f(V)$ for $V\in\mathcal H$. Suppose that $p\in f(V)$, where $V\in\mathcal L$, and let $\rho=\diam f(V)$. We claim that
\begin{equation}\label{eq-hop}
 |g(p')-g(p)|\le\frac{\eta(2)}{A}\,\rho
 \qquad\text{whenever }|p'-p|\le\rho.
\end{equation}
Indeed, there is a point $w\in f(V)$ with $|w-p|\ge\rho/2$. By \eqref{eq-qs} with $t=2$ we have $|g(p')-g(p)|\le\eta(2)|g(w)-g(p)|\le\eta(2)\diam V$, and $\diam V<\rho/A$ since $s(V)>A$.

Let us travel along $\Gamma$ from $u$ to $v$, making stops on the way, the first of them at $u$. At each stop $p$ we choose $V\in\mathcal L$ such that $p\in f(V)$, and make the next stop after traveling the distance $\rho=\diam f(V)$, or at $v$ if we reach it sooner. Since $\mathcal L$ is finite, we arrive at $v$ after finitely many stops. The distances $\rho$ chosen at all stops except the last one before $v$ add up to at most $\len(\Gamma)$, and the last one is at most $\diam f(W)$. Applying \eqref{eq-hop} to each pair of consecutive stops, and using \eqref{eq-path} and (i), we obtain
\[
 |g(u)-g(v)|\le\frac{\eta(2)}{A}\bigl(\len(\Gamma)+\diam f(W)\bigr)
 \le\frac{\eta(2)}{A}(4b+3)\diam W\le\frac{5\,\eta(2)}{A}\diam W.
\]
Together with \eqref{eq-lower} this yields $A\le10\,\eta(2)\,\eta(6/b)$, which contradicts the choice of~$A$.
\end{proof}

\section{Avoiding the holes}\label{sec-path}

In this section we prove Proposition~\ref{prop-path}. We will start with a line segment in $f(W)$ and modify it in several stages. At each stage the path is modified to avoid the images of the holes $V\in\mathcal H$ that were removed at the same step of the construction. The following lemma describes one stage. The small balls $B(z_i,qr)$ will contain the images of these holes, and the larger balls $B(z_i,r)$ provide the room for going around them.

\begin{lemma}\label{lem-detour}
Let $B(z_i,r)$ be finitely many disjoint balls in $\R^n$, and let $0<q\le1/20$. For every closed polygonal path $\gamma\colon S^1\to\R^n$ with $\diam\gamma>r$ there is a closed polygonal path $\widetilde\gamma\colon S^1\to\R^n$ such that
\begin{enumerate}[\upshape (i)]
\item $\widetilde\gamma$ is disjoint from all balls $B(z_i,qr)$;
\item $|\widetilde\gamma(t)-\gamma(t)|\le2r$ for all $t\in S^1$;
\item $\len(\widetilde\gamma)\le(1+C_nq^{n+1})\len(\gamma)$.
\end{enumerate}
\end{lemma}

The proof of Lemma~\ref{lem-detour}, which follows the method of Bishop \cite{BishopWeight}, \cite[Lemma~2.1]{BishopCarpet}, is given in Section~\ref{sec-detour}. Property (iii) controls the length of the path, while (ii) ensures that the path does not return to the sets that were avoided at the previous stages.

\begin{proof}[Proof of Proposition~\ref{prop-path}]
Let $W$ and $\mathcal H$ be as in the statement of the proposition. The number $j_0$, which depends only on $n$, $K$, and $A$, will be chosen so that \eqref{eq-tail} holds.

Let $R=b\diam W$. Since $s(W)\ge1$, Lemma~\ref{lem-distortion}(b) implies that $f(W)$ contains a ball $B$ of radius $R$. We start with the closed path of length $2R$ that traverses back and forth a line segment of length $R$ whose midpoint is the center of $B$. This path may intersect the sets $f(V)$ with $V\in\mathcal H$. To avoid them, we go through the steps $j$ at which the holes in $\mathcal H$ were removed, in increasing order, and modify the path once for each such~$j$.

Consider one of these steps $j$, and let $V\in\mathcal H$ be a hole removed at step $j$. Let $z_V$ be the image under $f$ of the common center of $V$ and $V^*$. By \eqref{eq-H} we have $\diam f(V^*)\ge\diam V^*=d_{j-1}$ and $\diam f(V)\le A\diam V=Ad_j$. Using Lemma~\ref{lem-distortion}(b), we obtain
\begin{equation}\label{eq-room}
 B(z_V,b\,d_{j-1})\subset f(V^*)\qquad\text{and}\qquad
 f(V)\subset\overline B(z_V,A\,d_j).
\end{equation}
For different holes removed at step $j$, the balls $B(z_V,b\,d_{j-1})$ are disjoint, because the cubes $V^*$ have disjoint interiors. We apply Lemma~\ref{lem-detour} to the current path, using the balls $B(z_V,r_j)$ for all $V\in\mathcal H$ removed at step $j$, and with $q=q_j$, where
\begin{equation}\label{eq-rq}
 r_j=\frac{b}{100}\,d_{j-1},\qquad q_j=\frac{200A}{b\,M_j},
 \qquad\text{so that } q_jr_j=2A\,d_j.
\end{equation}
The factor $1/100$ ensures that the path does not change much. The new path is disjoint from the ball $B(z_V,q_jr_j)$, which is twice as large as the ball that contains $f(V)$ in \eqref{eq-room}. This leaves a margin for the changes made at the later stages. Let $\Gamma$ be the path obtained after the last stage.

Lemma~\ref{lem-detour} requires that $q_j\le1/20$, and by (iii) it multiplies the length of the path by at most $1+C_nq_j^{n+1}$, where $C_n$ is the constant from that lemma.

We now choose $j_0$. Since the series $\sum q_j^{n+1}$ converges by \eqref{eq-sums}, there is $j_0$, depending only on $n$, $K$, and $A$, such that
\begin{equation}\label{eq-tail}
 q_j\le\frac1{20}\quad\text{for all }j>j_0,\qquad\text{and}\qquad
 \prod_{j>j_0}(1+C_nq_j^{n+1})\le2.
\end{equation}
All holes in $\mathcal H$ are removed after step $j_0$. Therefore, $q_j\le1/20$ at every stage, and the length of the path at most doubles during the process, so that $\len(\Gamma)\le4R$.

Lemma~\ref{lem-detour} also requires that the diameter of the current path be greater than $r_j$. To check this, we estimate how far the path can move. By (ii), each point of the path is moved by at most $2r_j$ when the holes removed at step $j$ are considered. Since $r_{i+1}\le r_i/3$ for all $i$, we have
\begin{equation}\label{eq-displacement}
 \sum_{i\ge j}2r_i\le3r_j\qquad\text{for every }j.
\end{equation}
If a hole $V\in\mathcal H$ is removed at step $j$, then $d_{j-1}=\diam V^*\le\diam W$ by \eqref{eq-H}, hence $r_j\le R/100$. Applying \eqref{eq-displacement} to the first of these steps, we see that during the entire process each point of the path is moved by at most $3R/100$. The initial path lies within distance $R/2$ from the center of $B$ and has diameter $R$. Therefore, all subsequent paths lie in $B$ and have diameter at least $R-6R/100>R/2>r_j$. This shows that Lemma~\ref{lem-detour} is applicable at every stage, that $\Gamma\subset f(W)$, and that $\diam\Gamma>R/2$. The proof of \eqref{eq-path} is complete.

It remains to show that $\Gamma$ is disjoint from $f(V)$ for every $V\in\mathcal H$. Suppose that $V$ is removed at step $j$. After Lemma~\ref{lem-detour} is applied with $r=r_j$, the distance from $z_V$ to the path is at least $q_jr_j=2A\,d_j$. By \eqref{eq-displacement}, afterwards each point of the path is moved by at most $3r_{j+1}=\frac{3b}{100}d_j<A\,d_j$. Therefore, the distance from $z_V$ to $\Gamma$ is greater than $A\,d_j$, and $\Gamma$ is disjoint from $f(V)$ by \eqref{eq-room}.
\end{proof}

\section{Detours}\label{sec-detour}

\begin{proof}[Proof of Lemma~\ref{lem-detour}]
By scaling we may assume that $r=1$. Let $L=\len(\gamma)$. We will modify $\gamma$ in three steps. First, the parts of $\gamma$ that come close to one of the centers $z_i$ are replaced by line segments. Then the path is translated by a small vector, chosen so that at most $C_nq^{n-1}L$ of these segments pass within distance $q$ of the corresponding centers. Finally, each segment that does so is replaced by a detour, which adds at most $40q^2$ to the length.

\smallskip
\emph{Step 1: straightening.} For each $i$ consider the set of all $t\in S^1$ such that $|\gamma(t)-z_i|<1/2$. This open set is not all of $S^1$, because $\diam\gamma>1$. Therefore, its connected components are open arcs, and $|\gamma-z_i|=1/2$ at their endpoints. If such an arc contains a point $t$ with $|\gamma(t)-z_i|<1/4$, we call it an \emph{excursion} toward $z_i$. During an excursion the distance from the path to $z_i$ decreases from $1/2$ to less than $1/4$ and then returns to $1/2$, which requires length at least $1/2$. The excursions are pairwise disjoint, since the balls $B(z_i,1/2)$ are. Hence there are at most $2L$ of them.

On each excursion we replace $\gamma$ by the line segment with the same endpoints, which we call the \emph{chord} of the excursion. The new path $\gamma_1$ is not longer than $\gamma$, and
\begin{equation}\label{eq-outside}
 |\gamma_1(t)-z_i|\ge1/4\quad\text{for all }i,
 \qquad\text{if $t$ does not belong to an excursion}.
\end{equation}

\smallskip
\emph{Step 2: translation.} Given a vector $v$ with $|v|<1/20$, consider the path $\gamma_1+v$. By \eqref{eq-outside}, outside of the excursions its distance from every $z_i$ is at least $1/4-1/20=1/5>q$. The chord $\sigma$ of an excursion toward $z_i$ lies in the closed ball of radius $1/2$ centered at $z_i$. Hence $\sigma+v\subset B(z_i,1)$, and so $\sigma+v$ is disjoint from $B(z_k,q)$ for $k\ne i$. If $\sigma+v$ meets $B(z_i,q)$, we say that the chord $\sigma$ is \emph{blocked}.

The chord $\sigma$ is blocked if and only if the distance from $v$ to the line segment $\{z_i-p:p\in\sigma\}$ is less than $q$. The set of all such vectors $v\in B(0,1/20)$ is contained in a cylinder of radius $q$ and length $1/10$, so its volume is at most $C_nq^{n-1}$. Since there are at most $2L$ chords, the number of blocked chords, averaged over $v\in B(0,1/20)$, is at most $C_nq^{n-1}L$. Fix a vector $v$ for which the number of blocked chords is at most $C_nq^{n-1}L$.

\smallskip
\emph{Step 3: detours.} Consider a blocked chord of an excursion toward $z=z_i$. Let $e_1$ and $e_2$ be the endpoints of the translated chord, and let $c$ be its midpoint. Since $|e_1-(z+v)|=|e_2-(z+v)|=1/2$, the midpoint $c$ is the point of the translated chord nearest to $z+v$. Since the chord is blocked, there is a point $p$ of the translated chord such that $|p-z|<q$. Then $|p-(z+v)|<q+1/20\le1/10$, and the Pythagorean theorem shows that the distances from $c$ to $z+v$ and to $p$ are both less than $1/10$. Hence the half-length $\ell=|e_1-c|$ satisfies
\[
 \ell^2=\frac14-|c-(z+v)|^2>\frac14-\frac1{100},
\]
which implies $\ell>2/5$. In particular, $e_1\ne e_2$.

Let $\nu$ be a unit vector orthogonal to $e_2-e_1$. We replace the translated chord by the broken line $\beta$ with vertices $e_1$, $c+4q\nu$, and $e_2$ (Figure~\ref{fig-detour}).

\begin{figure}[ht]
\centering
\begin{tikzpicture}[x=10.6cm,y=10.6cm,font=\small]
  \filldraw[fill=black!15,draw=black!60] (.055,.018) circle [radius=.05];
  \draw[black!55] (-.49,0) -- (.49,0);
  \draw[black!55,densely dashed] (-.245,0) -- (-.245,.1) -- (.245,.1) -- (.245,0);
  \draw[black!55,densely dotted] (0,0) -- (0,.2);
  \draw[line width=.95pt] (-.49,0) -- (0,.2) -- (.49,0);
  \fill (.03,0) circle [radius=.0045];
  \fill (0,0) circle [radius=.0045];
  \fill (-.49,0) circle [radius=.0045];
  \fill (.49,0) circle [radius=.0045];
  \node[below] at (-.49,-.005) {$e_1$};
  \node[below] at (.49,-.005) {$e_2$};
  \node[below left] at (.006,.002) {$c$};
  \node[below right,inner sep=1.5pt] at (.029,-.003) {$p$};
  \node[above] at (0,.2) {$c+4q\nu$};
  \node[left] at (-.248,.05) {$2q$};
  \node[above left] at (-.3,.085) {$\beta$};
  \draw[black!55,very thin] (.094,-.012) -- (.15,-.055);
  \node[right] at (.145,-.06) {$B(z,q)$};
\end{tikzpicture}
\caption{The detour $\beta$ around $B(z,q)$, drawn to scale with $q=1/20$. Over the middle half of the chord, the height of $\beta$ is at least $2q$.}
\label{fig-detour}
\end{figure}
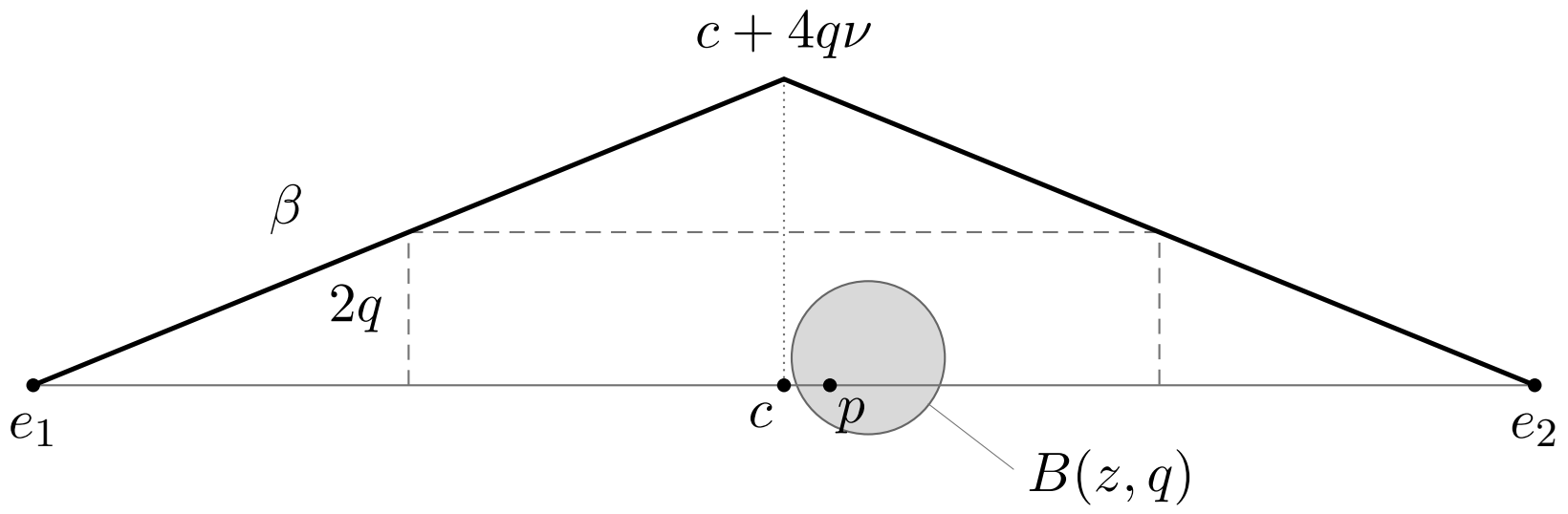

Let us show that $\beta$ is disjoint from $B(z,q)$. Since $|p-z|<q$, it suffices to check that $|x-p|\ge2q$ for every $x\in\beta$. Let $x'$ be the orthogonal projection of $x$ onto the translated chord, and let $\tau=|x'-c|$. Then $|x-x'|=4q(1-\tau/\ell)$. If $\tau\le\ell/2$, then $|x-p|\ge|x-x'|\ge2q$. If $\tau>\ell/2$, then
\[
 |x-p|\ge|x'-p|\ge\tau-|p-c|>\frac15-\frac1{10}\ge2q.
\]
Furthermore, $\beta\subset B(z,1)$, because the vertices of $\beta$ lie in this ball: their distances from $z$ are less than $\frac12+\frac1{20}$ for $e_1$ and $e_2$, and less than $\frac1{10}+\frac1{20}+4q$ for $c+4q\nu$. Therefore, $\beta$ is also disjoint from $B(z_k,q)$ for $k\ne i$. The length of $\beta$ exceeds the length of the chord by
\[
 2\sqrt{\ell^2+16q^2}-2\ell\le\frac{16q^2}{\ell}\le40q^2.
\]

Making such a detour for every blocked chord, we obtain a closed polygonal path $\widetilde\gamma$ that satisfies (i). Its length is at most $L+40q^2\cdot C_nq^{n-1}L$, which proves (iii). If $t$ belongs to an excursion toward $z_i$, then $\gamma(t)$ and $\widetilde\gamma(t)$ are both in $B(z_i,1)$, hence $|\widetilde\gamma(t)-\gamma(t)|<2$. For all other $t$ we have $|\widetilde\gamma(t)-\gamma(t)|=|v|<1/20$. This proves~(ii).
\end{proof}

\section{Hausdorff dimension}\label{sec-dimension}

The set $E$ constructed in Section~\ref{sec-carpet} has Hausdorff dimension $n$. When $n=2$, this is a result of Mackay, Tyson and Wildrick \cite[Proposition~3.1(iii)]{MTW}, which covers all such carpets with $M_j\to\infty$. When $n\ge3$, let $S\subset[0,1]^2$ be the planar carpet constructed with the same ratios $M_j$. Since only the central cubes are removed, every triadic cube whose projection to the first two coordinates is retained in the construction of $S$ is itself retained in the construction of $E$. Therefore, $S\times[0,1]^{n-2}\subset E$, and $\dim_HE\ge\dim_HS+(n-2)=n$.

We do not know whether a set with the property stated in Theorem~\ref{thm-main} can have smaller dimension. In the plane, a question of this kind was raised by Bishop \cite[Question~4.4]{BishopWeight}.

\begin{question}
Is there a compact set $E\subset\R^n$ with $\dim_HE<n$ such that no quasiconformal map $f\colon\R^n\to\R^n$ satisfies \eqref{eq-question}? If so, can the set $E$ in Theorem~\ref{thm-main} be chosen with $\dim_HE<n$?
\end{question}

By \cite[Corollary~4.3]{KM}, for every set $E\subset\R^n$ with $\dim_HE<1$ there is a quasiconformal map $f\colon\R^n\to\R^n$ such that, for every $x\in E$, $J_f(y)\to\infty$ as $y\to x$ outside a set of measure zero. In particular, \eqref{eq-question} holds on $E$. 

\section*{AI use disclosure}

The author used ChatGPT by OpenAI and Claude by Anthropic to test and generate ideas, carry out computations, search for references, and draft parts of the text. The author revised the manuscript and is responsible for its correctness. 

\bibliographystyle{plain}
\bibliography{references}

\end{document}